\documentclass[11pt,a4paper]{article}
\usepackage{fullpage}
\usepackage[margin=2.5cm]{geometry}
\usepackage{amsmath,amssymb,amsfonts,amsthm,mathtools,booktabs,microtype,upquote}
\usepackage[bookmarksnumbered,unicode,hidelinks]{hyperref}
\usepackage[capitalise]{cleveref}
\numberwithin{equation}{section}

\newtheorem{theorem}{Theorem}[section]
\newtheorem{lemma}[theorem]{Lemma}
\newtheorem{corollary}[theorem]{Corollary}

\newcommand{\co}{\mathrm{co}}
\newcommand{\unif}{\mathrm{unif}}
\newcommand{\susp}{\mathcal S}
\newcommand{\cliques}{\mathcal K}
\newcommand{\ind}{\mathbf{1}}
\allowdisplaybreaks[2]
\title{A note on the vanishing order conjecture}
\author{Xudong Yang\thanks{\raggedright\hangindent=1.8em\relax
School of Information Science and Engineering, Shandong University,
Qingdao, Shandong 266237, China.\newline
Email: \href{mailto:yangxudong@sdu.edu.cn}{\texttt{yangxudong@sdu.edu.cn}}.}}
\date{}
\hypersetup{pdftitle={A note on the vanishing order conjecture},pdfauthor={Xudong Yang}}
\begin{document}
\maketitle

\begin{abstract}
An ordering of the vertices of a \(k\)-graph is \(\ell\)-vanishing if each
\(\ell\)-set occupies the same positions in every edge containing it.
For every \(k>\ell\ge 3\), we construct a \(k\)-graph with nine edges and
zero \(\ell\)-degree Tur\'an density that admits no \(\ell\)-vanishing order.
This disproves a conjecture of Ai, Ding, Liu and Yang and shows that their
result guaranteeing an \((\ell+1)\)-vanishing order is best possible.
\end{abstract}

\section{Introduction}\label{sec:intro}

Let \(k\ge3\) and \(1\le\ell<k\) be integers. For a \(k\)-uniform hypergraph
\(H\), or \(k\)-graph for short, let \(\delta_\ell(H)\) be the minimum, over
all \(\ell\)-sets of vertices of \(H\), of the number of edges containing
the set. For a \(k\)-graph \(F\) with at least one edge, let
\(\operatorname{ex}_\ell(n,F)\) be the maximum of \(\delta_\ell(H)\) over
all \(n\)-vertex \(k\)-graphs \(H\) containing no copy of \(F\).
The \emph{\(\ell\)-degree Tur\'an density} of \(F\) is
\[
  \pi_\ell(F)=\lim_{n\to\infty}
  \frac{\operatorname{ex}_\ell(n,F)}{\binom{n-\ell}{k-\ell}}.
\]
Lo and Markstr\"om~\cite{LM} proved that this limit exists. When
\(\ell=k-1\), we write \(\pi_{\co}(F)=\pi_{k-1}(F)\) for the
\emph{codegree Tur\'an density} of \(F\).

One may ask which real numbers occur as \(\pi_\ell(F)\) when \(F\) ranges
over all \(k\)-graphs. For recent results on the distribution and
algebraic properties of these numbers, see~\cite{ADLYtree,XYdense,XYfields}.
Here we ask which \(k\)-graphs \(F\) satisfy \(\pi_\ell(F)=0\).
These are precisely the \(F\) for which, given any \(\varepsilon>0\),
every sufficiently large \(n\)-vertex \(k\)-graph \(H\) with
\(\delta_\ell(H)\ge\varepsilon\binom{n-\ell}{k-\ell}\) contains a copy of \(F\).

Following Ai, Ding, Liu and Yang~\cite{ADLY}, we call an ordering of
\(V(F)\) \emph{\(t\)-vanishing} if, on listing the vertices of each
edge in increasing order, every \(t\)-set occupies the same positions
in all edges containing it. For instance, a \(1\)-vanishing order
partitions the non-isolated vertices into \(k\) classes according to
their positions in an edge. Conversely, ordering the classes of a
\(k\)-partite \(k\)-graph consecutively gives a \(1\)-vanishing order.
More generally, every \(t\)-vanishing order is also \((t+1)\)-vanishing
for \(1\le t<k\), since the positions of a \((t+1)\)-set are determined
by those of its \(t\)-subsets.

For \(3\)-graphs, Ding, Liu, Wang and Yang~\cite{DLWY} proved that
zero codegree Tur\'an density implies zero uniform Tur\'an density
(see also~\cite{DLLWY}). By the characterization of Reiher, R\"odl and
Schacht~\cite{RRS}, it follows that every \(3\)-graph \(F\) with
\(\pi_2(F)=0\) admits a \(2\)-vanishing order. Ai, Ding, Liu and
Yang~\cite{ADLY} extended this conclusion to \(k\)-graphs for every
\(k\ge3\). For \(3\le\ell<k\), they showed that \(\pi_\ell(F)=0\)
guarantees an \((\ell+1)\)-vanishing order and conjectured that it
also guarantees an \(\ell\)-vanishing order~\cite[Conjecture~1.5]{ADLY}.
We disprove their conjecture for every such pair \(k,\ell\).

\begin{theorem}\label{thm:main}
For every pair of integers \(k>\ell\ge 3\), there is a \(k\)-graph \(F\)
with nine edges such that \(\pi_\ell(F)=0\) and \(F\) admits no
\(\ell\)-vanishing order.
\end{theorem}

Thus the index \(\ell+1\) in~\cite[Theorem~1.6(a)]{ADLY} is best possible.
The main idea can already be seen in the case \(k=4\) and \(\ell=3\).
Consider two edges \(\{a,b,c,e\}\) and
\(\{a,c,e,f\}\) of our \(4\)-graph. In alphabetical order their common
triple occupies positions \(1,3,4\) in the first edge and \(1,2,3\) in
the second. Placing \(b\) and \(f\) consecutively makes the positions
agree. We choose the other seven edges so that no single order works
for all pairs of edges. To show that the codegree Tur\'an density is
zero, we use the characterization of Lin and Zhou~\cite{LZ}. Their
layered coloring allows the common triple to occupy different positions
when, as in our construction, the two edges have different highest layers.

In \cref{sec:reduction} we use suspensions to reduce the proof to
\(\ell=3\). In \cref{sec:examples} we give separate constructions for
\(k=4\) and \(k\ge5\). In \cref{sec:uniform} we show that the same
examples have positive uniform Tur\'an density at level \(\ell-1\).

\section{Reduction to triples}\label{sec:reduction}

If two edges \(E,E'\) share at least \(\ell\) vertices, each common vertex
belongs to a common \(\ell\)-set. Since the order on that set is fixed,
an \(\ell\)-vanishing order gives each common vertex the same position
in \(E\) and \(E'\). We use this observation twice.

For an \(r\)-graph \(G\), let \(\susp G\) be the \((r+1)\)-graph obtained
by adding the same new vertex \(z\) to every edge of \(G\).
By Ai, Ding, Liu and Yang~\cite[Theorem~1.7]{ADLY}, for \(1\le t<r\),
\[
     \pi_{t+1}(\susp G)=0\quad\Longleftrightarrow\quad\pi_t(G)=0.
\]
Moreover, every \((t+1)\)-vanishing order of \(\susp G\) restricts to a
\(t\)-vanishing order of \(G\). Indeed, given two edges of \(G\) containing
the same \(t\)-set \(S\), the positions of the vertices of \(S\cup\{z\}\)
agree in the enlarged edges. Deleting \(z\) from both lists preserves
agreement on \(S\). Thus it suffices to construct, for every \(s\ge1\),
an \((s+3)\)-graph with nine edges, zero \(3\)-degree Tur\'an density
and no \(3\)-vanishing order.

We recall the sufficient direction of the characterization of Lin and
Zhou~\cite[Definition~1.4 and Theorem~1.5]{LZ} in this setting.
Write \([m]=\{1,\ldots,m\}\). Give each vertex a layer in \([m]\)
and a role in \([s]\), and order the vertices lexicographically by
layer and then by role, breaking ties arbitrarily. Color the pairs
contained in edges. These data form an \emph{\(s\)-layered coloring}
if the following hold.
\begin{enumerate}
\item[(i)] In each edge, precisely the last \(s\) vertices lie in its
highest layer and their roles are \(1,\ldots,s\), in order.
\item[(ii)] Edges with the same highest layer have the same layers and
roles in corresponding positions and the same colors on corresponding
pairs of positions.
\item[(iii)] In each edge, all pairs meeting its highest layer have
distinct colors.
\end{enumerate}
An \((s+3)\)-graph admitting such a coloring has zero \(3\)-degree
Tur\'an density.

For an arbitrary vertex order, put \(p_S(x)=|\{y\in S:y<x\}|\).
The observation at the start of this section gives the following rule
in a \(3\)-vanishing order. Whenever \(|E\cap E'|\ge3\),
\begin{equation}\label{eq:rank}
    p_{E\setminus E'}(x)=p_{E'\setminus E}(x)
    \qquad\text{for every }x\in E\cap E'.
\end{equation}
Indeed, the common vertices preceding \(x\) contribute equally to both
ranks. In particular, if the edges differ by exchanging \(y\) for \(z\),
no common vertex lies strictly between \(y\) and \(z\).

\section{The two constructions}\label{sec:examples}

We write \(abc\) for \(\{a,b,c\}\) and \(abX\) for \(\{a,b\}\cup X\),
and use the same convention for longer strings. In both constructions
we first specify an order witnessing a layered coloring. We then consider
an arbitrary candidate for a \(3\)-vanishing order.

\begin{lemma}\label{lem:four}
There is a \(4\)-graph with nine edges and zero codegree Tur\'an density
that admits no \(3\)-vanishing order.
\end{lemma}
\begin{proof}
Take vertices \(a,\ldots,i\) in alphabetical order, with successive layers
\(abcd,e,fg,hi\). Give every vertex role \(1\). The following table
specifies the edges and the colors of their pairs. The column \(pq\)
records the color of the pair in positions \(p,q\).
\[
\begin{array}{@{}lcccccc@{}}
\toprule
\text{Edges}&12&13&14&23&24&34\\
\midrule
abce,\ abde                       &1&1&2&1&3&4\\
acef                              &1&2&5&4&6&7\\
abfi,\ adfh,\ adfi,\ adgh,\ bdfh,\ cdgh&1&5&8&5&9&10\\
\bottomrule
\end{array}
\]
Every repeated pair has the same color in each occurrence. For example,
\(ae\) occurs in positions \(14\) and \(13\), both with color \(2\).
The layer sequences are \(1112,1123,1134\), respectively, and the entries
in columns \(14,24,34\) are distinct in each row. This is a \(1\)-layered
coloring, so the codegree Tur\'an density is zero.

Suppose there is a \(3\)-vanishing order. Reversing it if necessary,
assume \(a<b\). Comparing \(adfh\) with \(bdfh\) shows that neither
\(d\) nor \(f\) lies between \(a\) and \(b\). The pairs of edges
\(abfi,adfi\) and \(abce,acef\) show that \(a\) lies neither between
\(b\) and \(d\) nor between \(b\) and \(f\). Hence \(b<d\) and \(b<f\).
The first pair also excludes \(f\) from the interval between \(b\)
and \(d\), so \(d<f\). Next, \(abce,abde\) force \(b<c\), and
\(abce,acef\) force \(f<c\). We now have \(a<b<d<f<c\), contrary to
\eqref{eq:rank} for \(adgh,cdgh\), since \(d\) lies between \(a\) and \(c\).
\end{proof}

For \(s\ge2\) we use \eqref{eq:rank} to count vertices in an interval of the order.

\begin{lemma}\label{lem:many}
For each \(s\ge2\) there is an \((s+3)\)-graph \(G\) with nine edges
such that \(\pi_3(G)=0\) and \(G\) admits no \(3\)-vanishing order.
\end{lemma}
\begin{proof}
Take eight vertices \(a,b,c,d,e,f,u,v\) and three pairwise disjoint sets
\(X,Y,Z\) of further vertices, where \(|X|=|Y|=s-1\) and \(|Z|=s\).
The edges of \(G\) are grouped below according to their highest layer.
\[
\begin{array}{@{}cl@{}}
\toprule
\text{Highest layer}&\text{Edges}\\
\midrule
2&acdfX,\quad abefX\\
3&adfYu,\quad aefYu\\
4&bevZ,\quad acvZ,\quad devZ,\quad bcvZ,\quad aeuZ\\
\bottomrule
\end{array}
\]
For the coloring, take the layers in the order
\[
      (a,b,c,d,e),\qquad(f,X),\qquad(Y,u,v),\qquad(Z),
\]
with the indicated order within each layer and any fixed order on each
of \(X,Y,Z\). Give the first layer role \(1\) throughout. Assign roles
\(1,\ldots,s\) in order to each of the second and fourth layers.
In the third layer assign roles \(1,\ldots,s-1\) to \(Y\) and role \(s\)
to both \(u\) and \(v\).

Give every pair in the first layer color \(0\). In an edge with highest
layer \(h\), give the pair in positions \(p<q\) with \(q\ge4\) color
\((h,p,q)\). This is consistent since \(h\) is the higher layer of the
pair and, within each row, each vertex has a fixed position whenever
it occurs. It remains to match the colors on the first three positions
in each row. In the first row all three colors are \(0\). In the second
row \(adf\) and \(aef\) both inherit the color pattern
\(0,(2,1,4),(2,3,4)\) from the first row. In the last row the triple \(aeu\)
already has colors \(0,(3,1,s+3),(3,2,s+3)\) in positions \(12,13,23\).
Give the pairs involving \(v\) in the other four triples the corresponding
colors. These pairs were uncolored and the position of each of their
endpoints is fixed in this row. This gives an \(s\)-layered coloring,
so \(\pi_3(G)=0\).

Now suppose that \(G\) has a \(3\)-vanishing order, again oriented so that
\(a<b\). The vertices of \(X,Y,Z\) may occur anywhere in this order.
Comparing \(acdfX\) with \(adfYu\), and \(abefX\) with \(aefYu\), gives
\begin{equation}\label{eq:balance}
\begin{aligned}
 p_{cX}(x)&=p_{uY}(x) &&\text{for }x\in adf,\\
 p_{bX}(x)&=p_{uY}(x) &&\text{for }x\in aef.
\end{aligned}
\end{equation}
Taking \(x=a\) shows that \(b,c\) lie on the same side of \(a\), so
\(a<c\). Now compare \(acvZ\) with \(bcvZ\), then \(bcvZ\) with
\(bevZ\), and finally \(bevZ\) with \(devZ\). By \eqref{eq:rank}
we obtain \(b<c\), \(b<e\) and \(d<e\), in turn. The same comparisons
exclude all vertices of \(vZ\) from \((a,b),(c,e)\) and \((b,d)\),
respectively.

The edges \(adfYu,aefYu\) differ only in \(d,e\), so no vertex of
\(uY\) lies between \(d\) and \(e\). Applying \eqref{eq:balance} at
these two vertices, we get
\[
 p_X(d)+\ind_{\{c<d\}}=p_{uY}(d)=p_{uY}(e)=p_X(e)+1.
\]
Since \(p_X(d)\le p_X(e)\), we must have \(c<d\). Thus \(a<b<c<d<e\),
so the three intervals above together exclude \(vZ\) from \((a,e)\).

As \(|Z|\ge2\), the edge \(aeuZ\) shares at least three vertices with
each of \(acvZ\) and \(bevZ\). Comparing \(aeuZ\) with \(acvZ\) at \(a\)
shows that \(u,v\) lie on the same side of \(a\), since \(c,e\) both
follow \(a\). Comparing it with \(bevZ\) at \(e\) gives the same
conclusion at \(e\), since \(a,b\) both precede \(e\). Thus \(u\notin(a,e)\).
Finally, \(aefYu\) and \(aeuZ\) share \(aeu\), so
\[
       p_{fY}(a)=p_Z(a)=p_Z(e)=p_{fY}(e).
\]
Hence \(uY\) misses \((a,d)\), whereas \(cX\) meets it at \(c\).
This contradicts \eqref{eq:balance} at \(a\) and \(d\).
\end{proof}

\begin{proof}[Proof of \cref{thm:main}]
Put \(s=k-\ell\). Start with the \(4\)-graph of Lemma~\ref{lem:four} if
\(s=1\), and with the \((s+3)\)-graph of Lemma~\ref{lem:many} otherwise.
Suspending \(\ell-3\) times increases the uniformity to \(k\)
and preserves the number of edges. By
\cref{sec:reduction}, its \(\ell\)-degree Tur\'an density is zero and
it has no \(\ell\)-vanishing order.
\end{proof}

\section{A consequence for uniform Tur\'an densities}\label{sec:uniform}

For \(1\le j\le k-2\) and a \(j\)-graph \(J\), let \(\cliques_k(J)\) be the
collection of \(k\)-sets all of whose \(j\)-subsets are edges of \(J\). The \emph{uniform Tur\'an
density at level \(j\)}, denoted by \(\pi_{j,\unif}(F)\), is the supremum
of the \(d\in[0,1]\) such that for every \(\eta>0\) there are arbitrarily
large \(F\)-free \(k\)-graphs \(H\) satisfying
\[
 |E(H)\cap\cliques_k(J)|\ge d|\cliques_k(J)|-\eta |V(H)|^k
 \qquad\text{for every \(j\)-graph \(J\) on \(V(H)\)}.
\]

Ding, Liu, Wang and Yang~\cite{DLWY} proved that for \(3\)-graphs
\(\pi_{\co}(F)=0\) implies \(\pi_{1,\unif}(F)=0\).
For \(k\ge4\), the implication \(\pi_2(F)=0\Rightarrow\pi_{1,\unif}(F)=0\)
also holds, by the \(2\)-vanishing order theorem of Ai, Ding, Liu and
Yang~\cite[Theorem~1.4]{ADLY} and the characterization of Li and
Liu~\cite[Theorem~1.1]{LL}. The analogous implication fails for every
\(\ell\ge3\).
\begin{corollary}\label{cor:uniform}
For every \(k>\ell\ge3\) there is a \(k\)-graph \(F\) with nine edges
such that
\[
                 \pi_\ell(F)=0
                 \qquad\text{and}\qquad
                 \pi_{\ell-1,\unif}(F)>0.
\]
\end{corollary}
\begin{proof}
A \(k\)-graph has zero uniform Tur\'an density at level \(j\) if and only
if it admits a \((j+1)\)-vanishing order. This is due to Reiher, R\"odl
and Schacht~\cite[Theorem~6.1]{RRS} for \(j=k-2\) and to Li and
Liu~\cite[Theorem~1.1]{LL} for \(1\le j\le k-3\).
Take \(j=\ell-1\) and apply \cref{thm:main}.
\end{proof}

\section*{Statement on AI}
The author used AI to explore the constructions, develop the arguments
and refine the exposition. The author takes full responsibility for the
correctness of the proofs and for the content of the manuscript.

\bibliographystyle{abbrv}
\bibliography{references}
\end{document}